\pdfoutput=1
\documentclass[11pt]{article}

\usepackage{arxiv}

\usepackage[T1]{fontenc}
\usepackage{lmodern}
\usepackage[utf8]{inputenc}
\usepackage{amsmath,amssymb,amsthm}
\usepackage{mathtools}
\usepackage{enumerate}
\usepackage[numbers,sort&compress]{natbib}
\usepackage{xcolor}
\usepackage[colorlinks=true,
            citecolor=green,
            linkcolor=black,
            urlcolor=black]{hyperref}
\hypersetup{pdftitle={Acyclic and star colorings of hypercubes, grids and tori},pdfauthor={Alaittin K\i rt\i \c{s}o\u{g}lu}}

\theoremstyle{plain}
\newtheorem{theorem}{Theorem}[section]
\newtheorem{lemma}[theorem]{Lemma}
\newtheorem{proposition}[theorem]{Proposition}
\newtheorem{corollary}[theorem]{Corollary}
\newtheorem{conjecture}[theorem]{Conjecture}
\theoremstyle{definition}
\newtheorem{definition}[theorem]{Definition}

\newcommand{\chis}{\chi_{\mathrm{s}}}
\newcommand{\chia}{\chi_{\mathrm{a}}}
\newcommand{\F}{\mathbb{F}}
\newcommand{\Z}{\mathbb{Z}}
\newcommand{\bx}{\mathbin{\square}}

\title{Acyclic and star colorings of hypercubes, grids and tori}

\date{}

\author{Alaittin K\i rt\i \c{s}o\u{g}lu \\
  Applied Mathematics\\
  Illinois Institute of Technology\\
  Chicago, IL, USA\\
  \texttt{akirtisoglu@hawk.illinoistech.edu}
}

\renewcommand{\headeright}{}
\renewcommand{\undertitle}{}

\renewcommand{\shorttitle}{ACYCLIC AND STAR COLORINGS OF HYPERCUBES, GRIDS AND TORI}

\begin{document}
\maketitle

\begin{abstract}
An acyclic coloring is a proper vertex coloring with no bichromatic cycle, and a star coloring is a proper vertex coloring with no bichromatic path on four vertices. Let $G$ and $H$ be bipartite graphs that each admit a $2$-distance coloring with $k$ colors, that is, a coloring in which vertices at distance at most two receive distinct colors. We prove that the Cartesian product $G\bx H$ admits an acyclic coloring with $k+1$ colors and a star coloring with $k+2$ colors. Both bounds are sharp for every $k\ge3$. For the $d$-dimensional hypercube $Q_d$, we establish that $\chis(Q_d)\sim d/2$ as $d\to\infty$, improving the upper bound of $d+1$ due to Fertin, Raspaud and Reed. We also determine the exact values of both parameters in infinitely many dimensions, showing that $\chia(Q_d)=d/2+2$ and $\chis(Q_d)=d/2+3$ whenever $d=2^{r+1}-2$ with $r\ge2$. For $d\ge2$, we show that the star chromatic number is at most $d+3$ for every $d$-dimensional grid and at least $d+3$ for every $d$-dimensional torus. The grid bound is attained whenever all side lengths are sufficiently large. For tori, we show that under suitable divisibility conditions on the cycle lengths, the acyclic and star chromatic numbers are $d+2$ and $d+3$, respectively.
\end{abstract}

\keywords{Acyclic coloring \and star coloring \and hypercube \and grid \and Cartesian product \and $2$-distance coloring}


\section{Introduction}
All graphs considered in this paper are finite, simple and undirected. We denote by $P_n$ and $C_n$ the path and the cycle on $n$ vertices, respectively, and by $G\bx H$ the Cartesian product of graphs $G$ and $H$. A vertex coloring of a graph $G$ is \emph{proper} if adjacent vertices receive different colors. We call a path or cycle \emph{bichromatic} if exactly two colors appear on it. An \emph{acyclic coloring} of $G$ is a proper coloring in which no cycle is bichromatic, while a \emph{star coloring} is a proper coloring in which no path on four vertices is bichromatic. The minimum numbers of colors required for such colorings are called the \emph{acyclic chromatic number} $\chia(G)$ and the \emph{star chromatic number} $\chis(G)$, respectively.

A \emph{$2$-distance coloring} of $G$ is a vertex coloring in which any two distinct vertices at distance at most two receive different colors. The minimum number of colors in such a coloring is denoted by $\chi_2(G)$. Note that every $2$-distance coloring is a star coloring and every star coloring is acyclic. Hence
\[
  \chi(G)\leq\chia(G)\leq\chis(G)\leq\chi_2(G).
\]
Acyclic and star colorings were introduced in 1973 by
Gr\"unbaum~\cite{grunbaum1973acyclic}. Both notions have since
been studied extensively for various classes of graphs, including
Cartesian products of trees, paths, cycles and complete
graphs~\cite{fertin2004star,akbari2019star,fertin2003acyclic,
jamison2008acyclic,jamison2006acyclic}. For Cartesian products
of $d$ paths or cycles, an upper bound of $O(d)$ on the acyclic
chromatic number follows from a theorem of Alon, McDiarmid
and Reed~\cite{alon1991acyclic}, since the maximum
degree is at most $2d$ and any two distinct vertices have at
most two common neighbors.

Taking each of the $d$ factors to be $P_2$, we obtain the
$d$-dimensional hypercube $Q_d$. Its vertex set is $\{0,1\}^d$,
with two vertices adjacent when they differ in exactly one
coordinate. Although $Q_d$ is bipartite, both its acyclic and
star chromatic numbers grow linearly with $d$. Indeed, for $d\ge2$ we have
\begin{equation}\label{eq:known}
  \lfloor d/2\rfloor+2\le \chia(Q_d)\le\chis(Q_d)\le d+1,
\end{equation}
where the lower bound comes from counting edges in
forests~\cite{fertin2003acyclic} and the upper bound is due to
Fertin, Raspaud and Reed~\cite{fertin2004star}.
For star coloring, Shalu and Antony~\cite{shalu2022star}
proved the stronger lower bound
\begin{equation}\label{eq:SA}
  \chis(Q_d)\ge \lceil(d+5)/2\rceil \qquad(d\ge3).
\end{equation}
In this paper, we show that $\chis(Q_d)\sim d/2$ as $d\to\infty$ and that
both lower bounds are attained for infinitely many values of $d$.

More generally, a $d$-dimensional grid is a Cartesian product
of $d$ paths of arbitrary lengths. Fertin, Raspaud and Reed~\cite{fertin2004star}
proved that every $d$-dimensional grid has a star coloring with
$2d+1$ colors, and that at least $d+1$ colors are needed when
every factor has at least $d$ vertices. We improve the upper
bound to $d+3$ for $d\ge4$ and show that, for every $d\ge2$,
the star chromatic number is exactly $d+3$ whenever all factors
are sufficiently large.

Replacing the paths by cycles gives a $d$-dimensional torus. We show that every such torus requires at least $d+3$ colors in a star coloring for $d\ge2$. This was known for $d=2$~\cite{akbari2019star} and follows from a result of Antony and Shalu~\cite{antony2025star} whenever
one of the cycles has odd length. Under suitable divisibility
conditions on the cycle lengths, we show that the acyclic and
star chromatic numbers are $d+2$ and $d+3$, respectively.
In dimension three, Han et al.~\cite{han2016star}
conjectured that the star chromatic number is $6$ if all three
cycle lengths are even, and $7$ otherwise. We disprove the
second assertion by constructing an infinite family of
counterexamples, the smallest member of which is
$C_6\bx C_6\bx C_3$.

Our upper bounds rely on a construction that combines
$2$-distance colorings of the factors of a Cartesian product.
For graphs $G$ and $H$, let $k=\max\{\chi_2(G),\chi_2(H)\}$.
It follows from results of Jamison and
Matthews~\cite{jamison2008acyclic}
that $\chia(G\bx H)\le k+1$ whenever $k+1$ is prime.
We show that if $G$ and $H$ are bipartite, the same bound
holds without the primality assumption and
$\chis(G\bx H)\le k+2$ (Theorem~\ref{thm:product}).
Both bounds are sharp for every $k\ge3$
(Proposition~\ref{prop:crown}).

In Section~\ref{sec:products} we also bound
$\chis(G\bx H\bx L)$ when $G$ and $H$ are bipartite and $L$
is arbitrary. We apply these results to hypercubes in
Section~\ref{sec:cubes} and to grids and tori in
Section~\ref{sec:grids}.

\section{Colorings of Cartesian products}\label{sec:products}

Let $G$ and $H$ be graphs. We write $x\sim x'$ when the vertices $x$ and $x'$ are adjacent in a graph. The \emph{Cartesian product} $G\bx H$ has vertex set
$V(G)\times V(H)$, and two vertices $(x,y)$ and $(x',y')$ are adjacent if either $x\sim x'$ and $y=y'$, or $x=x'$ and $y\sim y'$. In the first case we call the edge a \emph{$G$-edge}, and in the second case an \emph{$H$-edge}.

For a vertex $v$ of a graph $G$ we write $N_G(v)$ for the set of its neighbors, and $d_G(u,v)$ denotes the distance between $u$ and $v$ in $G$. Note that a $2$-distance coloring of $G$ is a proper coloring that is injective on $N_G(v)$ for every vertex $v$. We write $[k]=\{1,\ldots,k\}$ for a set of $k$ colors, $\F_2=\{0,1\}$ for the field with two elements, and $\Z_k$ for the integers modulo $k$.
\begin{definition}[Product parity]\label{def:parity}
Let $G$ and $H$ be bipartite graphs. Fix proper $2$-colorings
$\pi_G:V(G)\to\F_2$ and $\pi_H:V(H)\to\F_2$. The \emph{parity} of a vertex
$(x,y)\in V(G\bx H)$ with respect to $\pi_G$ and $\pi_H$ is
\[
 p(x,y)=\pi_G(x)+\pi_H(y) \pmod 2.
\]
\end{definition}
Along every edge of $G\bx H$, exactly one of $\pi_G(x)$ and
$\pi_H(y)$ changes, so $p$ is a proper $2$-coloring of $G\bx H$.
Given $2$-distance colorings of $G$ and $H$, we use the parity
of $(x,y)$ to choose between the colors of $x$ and $y$ whenever
they differ.
\begin{lemma}\label{lem:product-proper}
Let $G$ and $H$ be bipartite graphs with $2$-distance colorings
$g:V(G)\to[k]$ and $h:V(H)\to[k]$. Fix arbitrary proper
$2$-colorings $\pi_G$ and $\pi_H$ of $G$ and $H$, respectively,
and let $p$ be the corresponding product parity. Define
\[
 D:=\{(x,y)\in V(G\bx H) \mid g(x)=h(y)\}.
\]
Choose $\infty\notin[k]$ and define $c:V(G\bx H)\to[k]\cup\{\infty\}$ by
\[
 c(x,y)=
 \begin{cases}
   \infty, & (x,y)\in D,\\
   g(x), & (x,y)\notin D,\ p(x,y)=0,\\
   h(y), & (x,y)\notin D,\ p(x,y)=1.
 \end{cases}
\]
Then $D$ is independent, and $c$ is a proper coloring of $G\bx H$. Moreover, every vertex has at most one $G$-neighbor and at most one $H$-neighbor in $D$.
\end{lemma}
\begin{proof}
Let $u = (x,y)$ and $v= (x',y')$ be adjacent vertices in $G \bx H$. On a $G$-edge we have $y=y'$ and $g(x)\ne g(x')$, so $g(x)=h(y)$ and $g(x')=h(y')$ cannot both hold. On an $H$-edge we have $x=x'$ and $h(y)\ne h(y')$, with the same conclusion. Therefore, $u$ and $v$ cannot lie in $D$ together, and $D$ is independent.

To see that $c$ is proper, note that if one of the endpoints lies in $D$, then $c(u)\ne c(v)$. If neither endpoint lies in $D$, order the endpoints so that $p(x,y)=0$ and $p(x',y')=1$. Their colors are $g(x)$ and $h(y')$, respectively. On a $G$-edge we have $h(y')=h(y)\ne g(x)$ because $(x,y)\notin D$, and on an $H$-edge we have $g(x)=g(x')\ne h(y')$ because $(x',y')\notin D$. Thus $c$ is proper.

Finally, a $G$-neighbor $(x',y)$ of a vertex $(x,y)$ lies in $D$ only if $g(x')=h(y)$, and this holds for at most one $x'\in N_G(x)$ because $g$ is injective on $N_G(x)$. The same argument applies to $H$-neighbors.
\end{proof}
\begin{lemma}\label{lem:product-path}
Let $g$ and $h$ be $2$-distance colorings of graphs $G$ and $H$.
\begin{enumerate}[(i)]
\item If $v_0v_1v_2v_3$ is a four-vertex path in $G\bx H$, where $v_j=(x_j,y_j)$, then
$g(x_0)\ne g(x_2)$ or $h(y_1)\ne h(y_3)$.
\item If $G$ and $H$ are bipartite and $D$ and $c$ are as in Lemma~\ref{lem:product-proper}, then every four-vertex path in
$(G\bx H)-D$ receives at least three colors under $c$.
\end{enumerate}
\end{lemma}
\begin{proof}
(i) Suppose that $g(x_0)=g(x_2)$ and $h(y_1)=h(y_3)$. The path gives $d_G(x_0,x_2)\le2$ and $d_H(y_1,y_3)\le2$. Since $g$ and $h$ are $2$-distance colorings, this implies $x_0=x_2$ and $y_1=y_3$. Consider the first two edges $v_0v_1$ and $v_1v_2$. Exactly one $G$-edge would give $x_0\ne x_2$, while two $G$-edges would also give $y_0=y_2$, yielding $v_0=v_2$. Thus both are $H$-edges. In the same way $y_1=y_3$ shows that the last two edges $v_1v_2$ and $v_2v_3$ are $G$-edges. This is impossible because the middle edge $v_1v_2$ cannot be both an $H$-edge and a $G$-edge.

(ii) Now suppose that $v_0v_1v_2v_3$ is a bichromatic path in $(G\bx H)-D$. Since the parity changes on each of the three edges, we may number the vertices so that their parities are $0,1,0,1$. As $c$ is proper, the two colors alternate, so $g(x_0)=c(v_0)=c(v_2)=g(x_2)$ and $h(y_1)=c(v_1)=c(v_3)=h(y_3)$, contrary to (i).
\end{proof}
\begin{theorem}[Product theorem]\label{thm:product}
Let $G$ and $H$ be bipartite graphs, and let $k$ be the maximum of $\chi_2(G)$ and $\chi_2(H)$. Then
\[
  \chia(G\bx H)\le k+1,\qquad
  \chis(G\bx H)\le k+2.
\]
\end{theorem}
\begin{proof}
Fix $2$-distance colorings $g:V(G)\to[k]$ and $h:V(H)\to[k]$, and let $D$ and $c$ be as in Lemma~\ref{lem:product-proper}.

\emph{Acyclic coloring.} The coloring $c$ is proper and uses at most $k+1$ colors by Lemma~\ref{lem:product-proper}. Suppose that there is a bichromatic cycle $C$ in $G \bx H$. It has at least four vertices
because $G\bx H$ is bipartite, so it meets $D$ by Lemma~\ref{lem:product-path}(ii). Since $D$ is a color class of $c$ and $C$ is bichromatic, the vertices of $C$ lie alternately in $D$ and in the class of some color $i\in[k]$.

Let $v=(x,y)$ be a vertex of $C$ of color $i$. We may assume that $p(v)=0$; the other case would be the same with the roles of $G$ and $H$ interchanged. Then $g(x)=i\ne h(y)$. Both neighbors of $v$ on $C$ lie in $D$, and by Lemma~\ref{lem:product-proper} at most one of them is an $H$-neighbor. So $C$ contains a $G$-neighbor $u=(x',y)$ of $v$ with $u\in D$, that is, with $g(x')=h(y)\ne i$.

Since $D$ is independent and $p(u)=1$, all neighbors of $u$ lie outside $D$ and have parity $0$. Thus the $H$-neighbors $(x',y'')$ of $u$ have color $g(x')\ne i$, and the $G$-neighbors $(x'',y)$ have the colors $g(x'')$, which are distinct because $g$ is injective on $N_G(x')$. Hence $u$ has at most one neighbor of color $i$, whereas both of its neighbors on $C$ have color $i$, a contradiction.

\emph{Star coloring.} Let $\infty_0,\infty_1$ be distinct colors outside $[k]$, which we call \emph{exceptional}. Let $c_{\mathrm s}$ be a new coloring of $G \bx H$ that agrees with $c$ outside $D$, and put $c_{\mathrm s}(x,y)=\infty_{\pi_G(x)}$ for $(x,y)\in D$. This splits the independent color class $D$ of $c$ according to the bipartition of $G$, so $c_{\mathrm s}$ is proper and uses at most $k+2$ colors. By Lemma~\ref{lem:product-proper}, a vertex $(x,y)$ has at most one $G$-neighbor $(x',y)$ and at most one $H$-neighbor $(x,y')$ in $D$. If both neighbors exist, their colors $\infty_{\pi_G(x')}$ and $\infty_{\pi_G(x)}$ differ because $x'\sim x$. Thus each vertex has at most one neighbor of each exceptional color. Suppose that a bichromatic four-vertex path $v_0v_1v_2v_3$ meets $D$. One of its two colors is exceptional, so either $v_0$ and $v_2$, or $v_1$ and $v_3$, have the same exceptional color. The vertex between them then has two neighbors of the same exceptional color, a contradiction. Since $c_{\mathrm s}=c$ outside $D$, Lemma~\ref{lem:product-path}(ii) also excludes a bichromatic four-vertex path disjoint from $D$. Hence, $c_{\mathrm s}$ is a star coloring of $G \bx H$.
\end{proof}
For arbitrary graphs $G$ and $H$, the results of Jamison and Matthews~\cite{jamison2008acyclic} give
\[
  \chia(G\bx H)\le\chia(K_k\bx K_k)\le\mathit{NP}(k),
\]
where $k=\max\{\chi_2(G),\chi_2(H)\}$ and $\mathit{NP}(k)$ is the least prime exceeding $k$. When $G$ and $H$ are bipartite, Theorem~\ref{thm:product} replaces $\mathit{NP}(k)$ by $k+1$.

The assumption that $G$ and $H$ are bipartite cannot be dropped in Theorem~\ref{thm:product}. For a counterexample, $\chi_2(C_3)=3$, whereas $\chia(C_3\bx C_3)=5$~\cite{jamison2008cycles} and $\chis(C_3\bx C_3)=6$~\cite{han2016star}. Moreover, Proposition~\ref{prop:crown} below shows that neither extra color can be saved in general, for any $k\ge3$.

\begin{lemma}[Lower bounds {\cite{fertin2003acyclic}, \cite{jamison2008cycles}, \cite{shalu2022star}}]\label{lem:lower}
Let $F$ be a graph with $n$ vertices that is regular of degree $2q\ge2$. Then
$\chia(F)\ge q+2$. Moreover, if $q\ge2$ and $F$ has a star coloring with $q+2$ colors, then $(q+1)(q+2)$ divides $n$.
\end{lemma}

\begin{proposition}[Sharpness]\label{prop:crown}
For $k\ge3$, let $B_k$ be the graph obtained from the
complete bipartite graph $K_{k,k}$ by deleting a perfect matching.
Then $\chi_2(B_k)=k$, and
\[
  \chia(B_k\bx B_k)=k+1,\qquad
  \chis(B_k\bx B_k)=k+2.
\]
\end{proposition}
\begin{proof}
Color the two endpoints of each deleted edge alike, using one color for each pair. Then every closed neighborhood $N(v) \cup \{v\}$ in $B_k$ contains each of the $k$ colors exactly once, so this is a $2$-distance coloring with $k$ colors. Conversely, a vertex and its $k-1$ neighbors
are pairwise at distance at most two, so every $2$-distance coloring needs $k$ colors. Hence $\chi_2(B_k)=k$. The graph $B_k\bx B_k$ is regular of degree $2(k-1)$ and has $4k^2$ vertices, so $\chia(B_k\bx B_k)\ge k+1$ by Lemma~\ref{lem:lower}. If $k\ge4$, a star coloring of $B_k\bx B_k$ with $k+1$ colors would give $k(k+1)\mid4k^2$ by the same lemma. Since $k$ and $k+1$ are coprime, this implies $k+1\mid4$, which is impossible. If $k=3$, then $B_3=C_6$, and $C_6\bx C_6$ contains $P_4\bx P_4$ as a subgraph, so
$\chis(B_3\bx B_3)\ge\chis(P_4\bx P_4)=5$ by~\cite{fertin2004star}. Therefore, $\chis(B_k\bx B_k)\ge k+2$. The upper bounds follow from Theorem~\ref{thm:product}.
\end{proof}
If $G$ and $H$ are bipartite and regular of degree $\Delta\ge1$ with $\chi_2(G)=\chi_2(H)=\Delta+1$, then $\chia(G\bx H)=\Delta+2$ and $\Delta+2\le\chis(G\bx H)\le\Delta+3$, by Theorem~\ref{thm:product} and Lemma~\ref{lem:lower}. For nonregular graphs, the bounds of Theorem~\ref{thm:product} can be far from sharp. For example, the star $K_{1,n}$ with center $v$ has $\chi_2(K_{1,n})=n+1$, but coloring
each vertex $(x,y)$ of $K_{1,n}\bx K_{1,n}$ according to which of $x$ and $y$ are equal to vertex $v$ gives a star coloring with four colors, since any two of its color classes induce a disjoint union of stars.

We now turn to products of three graphs. In Lemma~\ref{lem:product-proper} the vertices of parity $0$ and the vertices of parity $1$ take their colors from the same set $[k]$, which is why the set $D$ is needed. If the two kinds of vertices are instead
colored from two disjoint sets of colors, then $D$ is not needed, and a third factor $L$ with $\chis(L)\le\min\{\chi_2(G),\chi_2(H)\}$ can be added without increasing the number $\chi_2(G)+\chi_2(H)$ of colors.
\begin{theorem}[Three factors]\label{thm:three}
Let $G$ and $H$ be bipartite graphs and let $L$ be any graph. With
$t=\chis(L)$, we have
\[
 \chis(G\bx H\bx L)
 \le \max\{\chi_2(G),t\}+\max\{\chi_2(H),t\}.
\]
\end{theorem}
\begin{proof}
Put $k_0=\max\{\chi_2(G),t\}$ and $k_1=\max\{\chi_2(H),t\}$. By the choice of $k_0$ and
$k_1$ there are $2$-distance colorings $g:V(G)\to\Z_{k_0}$ and $h:V(H)\to\Z_{k_1}$, and
star colorings $f_0:V(L)\to\Z_{k_0}$ and $f_1:V(L)\to\Z_{k_1}$. Let $p$ be a product parity on $G\bx H$, and define a
coloring $c$ of $G\bx H\bx L$ by
\begin{equation}\label{eq:three}
 c(x,y,w)=
 \begin{cases}
 (0,\,g(x)+f_0(w)),& p(x,y)=0,\\
 (1,\,h(y)+f_1(w)),& p(x,y)=1.
 \end{cases}
\end{equation}
The coloring $c$ uses at most $k_0+k_1$ colors. Along a $G$-edge or an $H$-edge the
parity $p(x,y)$ changes, so the first entries of its endpoints differ. Along an
$L$-edge $x$ and $y$ are fixed, so the first entries agree, and the second entries
differ because $f_0$ and $f_1$ are proper. Thus $c$ is proper.

Assume that a path on four vertices alternates between two colors. We obtain a
contradiction in each of two cases.

\emph{Case 1: the two colors have the same first entry $i\in\{0,1\}$.} Then all three
edges of the path are $L$-edges, so its vertices are $(x,y,w_0),\dots,(x,y,w_3)$ with
$x$ and $y$ fixed, where $w_0w_1w_2w_3$ is a path in $L$. By~\eqref{eq:three}, the second
entries of their colors are obtained by adding the same constant to
$f_i(w_0),\ldots,f_i(w_3)$. Hence $w_0w_1w_2w_3$ is bichromatic under $f_i$,
contradicting the fact that $f_i$ is a star coloring of $L$.

\emph{Case 2: the two colors have different first entries.} Then no edge of the path
is an $L$-edge, so its vertices are $(x_0,y_0,w),\dots,(x_3,y_3,w)$ with $w$ fixed, where
$(x_0,y_0)\cdots(x_3,y_3)$ is a path in $G\bx H$. Numbering the vertices from the other
end if necessary, we may assume that $p(x_0,y_0)=0$. Then $p(x_2,y_2)=0$ and
$p(x_1,y_1)=p(x_3,y_3)=1$. Since $c(x_0,y_0,w)=c(x_2,y_2,w)$, we have
$g(x_0)+f_0(w)=g(x_2)+f_0(w)$ and hence $g(x_0)=g(x_2)$. In the same way the second and
fourth vertices give $h(y_1)=h(y_3)$. This contradicts
Lemma~\ref{lem:product-path}(i).
\end{proof}

In the next two sections, we apply Theorem~\ref{thm:product} to
hypercubes and products of even cycles. We also use Theorem~\ref{thm:three} for hypercubes in Corollary~\ref{cor:iteration} and for products of three cycles in Corollary~\ref{cor:threecycles}.

\section{Hypercubes}\label{sec:cubes}

Fertin, Godard and Raspaud~\cite{fertin2003acyclic} raised the
problem of determining the acyclic chromatic number of the
hypercube and suggested that $\chia(Q_d)=\lfloor d/2\rfloor+2$
might hold for every $d\ge2$ (see Jamison and
Matthews~\cite{jamison2008acyclic}). Towards this
problem, Jamison and Matthews~\cite{jamison2008acyclic}
proved that
\[
  2^r+1\le\chia(Q_{2^{r+1}-2})\le\mathit{NP}(2^r)
  \qquad (r\ge1).
\]
Thus the proposed equality holds whenever $d=2^{r+1}-2$ and
$2^r+1$ is a Fermat prime. However, the five known Fermat primes
give only the dimensions $2$, $6$, $30$, $510$ and $131070$.
Together with the result of \"Osterg\aa rd~\cite{ostergaard2004hypercube}
that $\chi_2(Q_m)\sim m$, the results of Jamison and
Matthews~\cite{jamison2008acyclic} imply that $\chia(Q_d)\sim d/2$ as $d\to\infty$.

For star coloring, Han et al.~\cite{han2016star}
determined $\chis(Q_d)$ for $2\le d\le6$. In particular,
$\chis(Q_3)=4$, $\chis(Q_4)=5$ and $\chis(Q_6)=6$.
We show that the primality assumption in the acyclic case can
be dropped and that analogous results hold for star coloring.
Since $Q_{n+m}=Q_n\bx Q_m$, Theorem~\ref{thm:product} allows us
to bound both chromatic numbers in terms of $\chi_2(Q_n)$ and
$\chi_2(Q_m)$. We therefore recall the following result of Wan.

\begin{lemma}[Wan~{\cite{wan1997near}}]\label{lem:syndrome}
If $1\le m\le2^r-1$, then $\chi_2(Q_m)\le2^r$, with equality for $m=2^r-1$.
\end{lemma}

\begin{corollary}[Hypercubes]\label{cor:starcube}
As $d\to\infty$, we have
\[
 \chia(Q_d)\sim\chis(Q_d)\sim d/2.
\]
Moreover, for $d=2^{r+1}-2$, we have
\[
 \chia(Q_d)=\frac d2+2\quad\text{for }r\ge1,\qquad
 \chis(Q_d)=\frac d2+3\quad\text{for }r\ge2.
\]
\end{corollary}
\begin{proof}
Let $d\ge2$ and put $m=\lceil d/2\rceil$. Since $Q_d=Q_{d-m}\bx Q_m$ and $Q_{d-m}$ is a subgraph of $Q_m$, Theorem~\ref{thm:product} gives
\[
 \chia(Q_d)\le\chi_2(Q_m)+1,\qquad
 \chis(Q_d)\le\chi_2(Q_m)+2.
\]
\"Osterg\aa rd~\cite{ostergaard2004hypercube} proved that $\chi_2(Q_m)\sim m$ as $m\to\infty$. Hence both upper bounds are asymptotic to $d/2$, as is the lower bound in~\eqref{eq:known}.

If $d=2^{r+1}-2$, then $m=2^r-1$, so by Lemma~\ref{lem:syndrome} we have $\chi_2(Q_m)=2^r=d/2+1$. Thus the two upper bounds are $d/2+2$ and $d/2+3$, which meet the lower bounds in~\eqref{eq:known} and~\eqref{eq:SA} for $r\ge1$ and $r\ge2$, respectively.
\end{proof}

\noindent\emph{Remark.} The construction of Jamison and Matthews~\cite{jamison2008acyclic} cannot yield the asymptotic bound for star colorings in Corollary~\ref{cor:starcube}. Indeed, write $Q_d=Q_m\bx Q_{d-m}$, where $1\le m<d$. Their coloring has the form $c(x,y)=f(g(x),h(y))$, where $g$ and $h$ are $2$-distance colorings of $Q_m$ and $Q_{d-m}$ with $s$ and $t$ colors, respectively, and $f$ is an acyclic coloring of $K_s\bx K_t$. We show that if $c$ is a star coloring with $k$ colors, then $k\ge 3d/4+1$.

Since $g$ and $h$ are injective on neighborhoods and $f$ is proper, each vertex has at most one neighbor of any given color in each factor direction. Thus any two color classes $V_i$ and $V_j$ induce a disjoint union of stars of maximum degree at most two, with at most $\frac23(|V_i|+|V_j|)$ edges in all. Summing over all pairs of colors, we obtain
\[
 \frac d2\,2^d=|E(Q_d)|\le \frac23\sum_{i<j}(|V_i|+|V_j|)=\frac23(k-1)2^d,
\]
which gives the desired bound.

By expressing a hypercube as a Cartesian product of three smaller hypercubes, we obtain a recursive upper bound on its star chromatic number.

\begin{corollary}[Three cube factors]\label{cor:iteration}
Let $r\ge1$. If $\chis(Q_\ell)\le2^r$, then $\chis(Q_{\ell+2^{r+1}-2})\le2^{r+1}$.
Consequently,
\[
   \chis(Q_d)\le2^r\qquad\text{whenever }1\le d\le2^{r+1}-2r-1.
\]
\end{corollary}
\begin{proof}
Put $m=2^r-1$, so that $\chi_2(Q_m)=2^r$ by Lemma~\ref{lem:syndrome}. If $\chis(Q_\ell)\le2^r$, then Theorem~\ref{thm:three} with $G=H=Q_m$ and $L=Q_\ell$ gives $\chis(Q_{2m+\ell})\le2^{r+1}$, which is the first assertion.

For the second assertion set $d_r=2^{r+1}-2r-1$. Since $Q_d$ is a subgraph of $Q_{d_r}$ for $d\le d_r$, it suffices to prove that $\chis(Q_{d_r})\le2^r$. We use induction on $r$. For $r=1$ we have $d_1=1$ and $\chis(Q_1)=2$. If $\chis(Q_{d_r})\le2^r$, then the first assertion with $\ell=d_r$ gives $\chis(Q_{d_{r+1}})\le2^{r+1}$, because $d_r+2^{r+1}-2=d_{r+1}$.
\end{proof}
Corollary~\ref{cor:iteration} improves the upper bound $d+1$ in~\eqref{eq:known} whenever $2^r\le d\le2^{r+1}-2r-1$. For instance, taking $r=3$ gives $\chis(Q_8),\chis(Q_9)\le8$, whereas~\eqref{eq:known} gives upper bounds of $9$ and $10$, respectively. Similarly, taking $r=4$ and $r=5$ yields $\chis(Q_{23})\le16$ and $\chis(Q_{53})\le32$, respectively. For the acyclic chromatic number, a bound of a similar form was obtained by Jamison and Matthews~\cite{jamison2008acyclic}.

For $Q_9=Q_3\bx Q_3\bx Q_3$, we can write the coloring explicitly. Consider the linear map $\sigma:\F_2^3\to\F_2^2$ given by
\[
 \sigma(x_1,x_2,x_3)=(x_2+x_3,x_1+x_3).
\]
Since the three unit vectors have distinct nonzero images under $\sigma$, neither a unit vector nor the sum of two distinct unit vectors belongs to its kernel. Thus $\sigma$ is a $2$-distance coloring of $Q_3$ with four colors, and in particular a star coloring. The proof of Theorem~\ref{thm:three} works without change when $\Z_4$ is replaced by $\F_2^2$ with componentwise addition. Taking $g=h=f_0=f_1=\sigma$ in~\eqref{eq:three}, and using that $\sigma$ is linear, we obtain, for $x,y,w\in\F_2^3$,
\[
 c(x,y,w)=
 \begin{cases}
 (0,\sigma(x+w)),& |x|+|y|\text{ even},\\
 (1,\sigma(y+w)),& |x|+|y|\text{ odd},
 \end{cases}
\]
where $|x|$ denotes the number of coordinates of $x$ equal to $1$.

\section{Grids and tori}\label{sec:grids}

Throughout this section, we write $G_d=G(n_1,\ldots,n_d)$ and
$TG_d=TG(n_1,\ldots,n_d)$ for the $d$-dimensional grid and torus, respectively, where $n_i$ is the order of the $i$th factor. We assume that $n_i\ge2$ for grids and $n_i\ge3$ for tori.

Fertin, Raspaud and Reed~\cite{fertin2004star} proved that $\chis(G_d)\le2d+1$ and that $\chis(G_d)\ge d+1$ whenever each $n_i\ge d$. For $d=2$, they showed that $\chis(G(n,m))=5$ whenever $n,m\ge4$~\cite{fertin2004star}, while Han et al.~\cite{han2016star} proved that $\chis(G_3)=6$ whenever $n_1\ge3$
and $n_2,n_3\ge4$. These results suggest that the star chromatic number of a sufficiently large $d$-dimensional grid might be $d+3$. We show that this is indeed the case.

To establish the upper bound, we first consider tori, since every grid is a subgraph of a torus of the same dimension. Fertin, Raspaud and Reed~\cite{fertin2004star} proved that $d+2\le\chis(TG_d)\le2d^2+d+1$, where the upper bound can be reduced to $2d+1$ if every $n_i$ is divisible by $2d+1$. P\'or and Wood~\cite{por2009colourings} subsequently obtained the linear bound $\chi_2(TG_d)\le6d+O(\log d)$. More recently, Ago and
Slivkov\'a~\cite{ago2026star} showed that $\chis(TG_d)\le2d+1$ whenever each $n_i$ is even or greater than $2d+3$. Our construction relies on Theorem~\ref{thm:product} and the following $2$-distance colorings of products of cycles.

\begin{lemma}\label{lem:linear}
Let $q\ge1$ be an integer and let $F=C_{n_1}\bx\cdots\bx C_{n_s}$, where $1\le
s\le q$.
\begin{enumerate}[(i)]
\item If $2q+1$ divides every $n_i$, then $\chi_2(F)\le2q+1$.
\item If $2q+2$ divides every $n_i$, then $\chi_2(F\bx K_2)\le2q+2$.
\end{enumerate}
\end{lemma}

\begin{proof}
Following Fertin, Raspaud and Reed~\cite{fertin2004star}, we color $v=(v_1,\ldots,v_s)$ in (i) by $\sum_{i=1}^s iv_i$ modulo $2q+1$. In (ii), we color $(v,\beta)$ by $\sum_{i=1}^s iv_i+(q+1)\beta$ modulo $2q+2$,
where $\beta\in\{0,1\}$.

Since each $n_i$ is divisible by the corresponding modulus, the two neighbors in direction $i$ differ in color from the given vertex by $i$ and $-i$. In (ii), the additional neighbor differs in color by $q+1$. As $s\le q$, these differences are nonzero and pairwise distinct in each case. Thus every vertex
and its neighbors receive pairwise distinct colors, as required.
\end{proof}

For odd $d$, we also use locally injective homomorphisms. A homomorphism $\varphi:G\to H$ is \emph{locally injective} if its restriction to $N_G(v)$ is injective for every vertex $v$ of $G$. The star coloring assertion of the following lemma was proved by Antony and Shalu~\cite{antony2025star}.

\begin{lemma}\label{lem:local}
If there is a locally injective homomorphism from $G$ to $H$, then
\[
 \chia(G)\le\chia(H),\qquad \chis(G)\le\chis(H).
\]
\end{lemma}
\begin{proof}
Let $\varphi:G\to H$ be a locally injective homomorphism and let $c$ be a proper coloring of $H$. Clearly, $c\circ\varphi$ is a proper coloring of $G$.

If $c$ is acyclic, a bichromatic cycle in $G$ would map to a bichromatic closed walk in $H$ without immediate backtracking, which is impossible since any two color classes of $c$ induce a forest.

Similarly, if $c$ is a star coloring, a bichromatic path on four vertices in $G$ would map to a bichromatic walk of length three without immediate backtracking. No such walk exists in a star.
\end{proof}

Before giving the construction, we establish a matching lower bound for tori. In dimension two, Jamison and Matthews~\cite{jamison2008cycles} showed
that $\chia(C_m\bx C_n)=4$ unless $m=n=3$, while Akbari et
al.~\cite{akbari2019star} proved that $\chis(C_m\bx C_n)=5$ except for $C_3\bx C_3$ and $C_3\bx C_5$.

For $d\ge2$, the lower bound $\chis(TG_d)\ge d+3$ also follows from a result of Antony and Shalu~\cite{antony2025star} whenever one of the cycle lengths is odd. Indeed, they showed that a $2d$-regular graph admitting a star
coloring with $d+2$ colors cannot contain $C_{2r+1}\bx K_2$ as a subgraph. An odd cycle factor together with an edge in another factor gives precisely such a subgraph when all remaining coordinates are fixed. The following proof also
covers products of even cycles.

\begin{theorem}\label{thm:toruslower}
For every $d\ge2$ and $n_1,\ldots,n_d\ge3$, we have $\chis(TG_d)\ge d+3$.
\end{theorem}

\begin{proof}
Suppose that $TG_d$ admits a star coloring $c$ with $d+2$ colors. We identify its vertices with the elements of $\Z_{n_1}\times\cdots\times\Z_{n_d}$ and write
$e_1,\ldots,e_d$ for the standard unit vectors. We first recall the counting argument underlying the orientation method of Antony and Shalu~\cite{antony2025star}, since we will also need it for grids. For each
vertex $v$, let
\[
 S(v)=\{u\in N(v):c(u)\text{ appears exactly once in }N(v)\}.
\]
Since the $2d$ neighbors of $v$ receive at most $d+1$ colors, at least one color is repeated, so $|S(v)|\le d$. For every edge $uv$, either $u\in S(v)$ or $v\in S(u)$, since otherwise there would be a bichromatic path on four vertices with
middle edge $uv$. Thus
\[
 d|V(TG_d)|=|E(TG_d)|\le\sum_{v\in V(TG_d)}|S(v)|\le d|V(TG_d)|.
\]
Equality holds throughout, so exactly one of $u\in S(v)$ and $v\in S(u)$ holds for each edge $uv$. Moreover, $|S(v)|=d$ for every $v$, and the remaining $d$ neighbors of $v$ all receive the same color, which we denote by $r(v)$.

Orienting $vu$ from $v$ to $u$ when $u\in S(v)$ gives the orientation of Antony and Shalu, in which the in-neighbors of $v$ all have color $r(v)$ (see also~\cite{antony2025star} for the orientations of
four-cycles).

We now show that exactly one of $v+e_i$ and $v-e_i$ belongs to $S(v)$ for each $i$. Suppose that both belong to $S(v)$ and put $u=v+e_i$. Then $r(u)=c(v)$. For each of the $d$ neighbors $w$ of $v$ colored $r(v)$, the vertex $w+e_i$ is adjacent to both $u$ and $w$. Since $v\in S(w)$, we have $c(w+e_i)\ne c(v)$, so
$w+e_i\in S(u)$. These $d$ vertices therefore receive distinct colors, none of which can be $c(v)$, $r(v)$ or $c(u)$. This leaves only $d-1$ colors, a contradiction. The assertion now follows from $|S(v)|=d$.

Fix a vertex $v$. By reversing coordinate directions if necessary, we may assume that $S(v)=\{v+e_1,\ldots,v+e_d\}$. Write $a=c(v)$, $b=r(v)$ and $a_i=c(v+e_i)$ for $1\le i\le d$. We claim that
\begin{equation}\label{eq:opposite-torus}
 r(v-e_i)=a_i\qquad(1\le i\le d).
\end{equation}
For $j\ne i$, let $w=v-e_i$, $u=v+e_j$ and $z=v-e_i+e_j$. Since $v\in S(w)$, we have $c(z)\ne a$. As $r(u)=a$, it follows that $z\in S(u)$, whence $r(z)=a_j$. Now $c(w)=b\ne a_j$, so $w\in S(z)$ and hence $c(z)=r(w)$. Since $z$ is adjacent to $u$, this gives $r(w)\ne a_j$ for every $j\ne i$. Also, $r(w)\ne a$ since
$v\in S(w)$, and $r(w)\ne b$ by properness. The only remaining color is $a_i$, proving~\eqref{eq:opposite-torus}.

Finally, choose $i\ne j$ and put $x=v+e_i+e_j$. The preceding argument gives
\[
 c(v+e_i-e_j)=r(v-e_j)=a_j.
\]
Since $r(v+e_i)=a$, the vertex $v+e_i-e_j$ belongs to $S(v+e_i)$, while its opposite neighbor $x$ does not. Applying~\eqref{eq:opposite-torus} at $v+e_i$ with the $j$th direction reversed gives $r(x)=a_j$. Interchanging $i$ and $j$ gives $r(x)=a_i$, contradicting $a_i\ne a_j$.
\end{proof}

\begin{corollary}[Tori]\label{cor:torus}
Let $d\ge2$ and let $TG_d=TG(n_1,\ldots,n_d)$. Suppose that one of the following holds.
\begin{enumerate}[(i)]
\item $d$ is even and every $n_i$ is divisible by $2(d+1)$.
\item $d$ is odd, $n_1,\ldots,n_{d-1}$ are divisible by $d+1$, and $n_d$ is divisible by $4$.
\end{enumerate}
Then
\[
 \chia(TG_d)=d+2,\qquad \chis(TG_d)=d+3.
\]
\end{corollary}

\begin{proof}
Suppose first that $d=2m$ and write $TG_d=F_1\bx F_2$, where each $F_i$ is a product of $m$ cycles. Since every cycle length is divisible by $2(d+1)$, both factors are bipartite and admit a $2$-distance coloring with $2m+1=d+1$ colors by Lemma~\ref{lem:linear}(i). Hence Theorem~\ref{thm:product} gives
$\chia(TG_d)\le d+2$ and $\chis(TG_d)\le d+3$.

Now suppose that $d=2m+1$ and write $TG_d=F_1\bx F_2\bx C_{n_d}$, where each $F_i$ is a product of $m$ cycles. Let
\[
 T=(F_1\bx K_2)\bx(F_2\bx K_2).
\]
Since the cycle lengths in $F_1$ and $F_2$ are divisible by $d+1=2m+2$, both factors of $T$ are bipartite and admit a $2$-distance coloring with $d+1$ colors by Lemma~\ref{lem:linear}(ii). Thus Theorem~\ref{thm:product} gives $\chia(T)\le
d+2$ and $\chis(T)\le d+3$. Since $4\mid n_d$, mapping successive vertices of $C_{n_d}$ cyclically to $(0,0)$, $(0,1)$, $(1,1)$, $(1,0)$ defines a locally injective homomorphism $\varphi:C_{n_d}\to K_2\bx K_2$. Writing
$\varphi(j)=(\varphi_1(j),\varphi_2(j))$, we obtain a locally injective homomorphism from $TG_d$ to $T$ by mapping $(x,y,j)$ to $((x,\varphi_1(j)),(y,\varphi_2(j)))$. The desired upper bounds now follow from Lemma~\ref{lem:local}.

In either case, $TG_d$ is $2d$-regular, so Lemma~\ref{lem:lower} gives $\chia(TG_d)\ge d+2$. Theorem~\ref{thm:toruslower} gives $\chis(TG_d)\ge d+3$.
\end{proof}

When $d=2m+1$ and every $n_i$ is divisible by $2(d+2)$, we can instead partition the cycles into two groups of $m$ and $m+1$ cycles. By Lemma~\ref{lem:linear}(i), both products admit a $2$-distance coloring with $d+2$ colors, so Theorem~\ref{thm:product} gives $\chia(TG_d)\le d+3$ and $\chis(TG_d)\le d+4.$

Under the divisibility conditions of Corollary~\ref{cor:torus}, the upper bound $d+3$ improves on the bound $2d+1$ of Ago and
Slivkov\'a~\cite{ago2026star} for every $d\ge3$.

\begin{corollary}[Grids]\label{cor:grid}
For every $d\ge2$ and every $d$-dimensional grid $G_d$,
\[
  \chis(G_d)\le d+3 .
\]
\end{corollary}
\begin{proof}
Every $d$-dimensional grid is a subgraph of a torus satisfying the hypotheses of Corollary~\ref{cor:torus}, since we may choose each cycle length to be an arbitrarily large multiple of $4(d+1)$. The bound follows by restriction.
\end{proof}

For $d\ge4$, Corollary~\ref{cor:grid} improves the upper bound $2d+1$ of Fertin, Raspaud and Reed~\cite{fertin2004star}. For acyclic colorings, the stronger bound $\chia(G_d)\le d+1$ is already known~\cite{fertin2003acyclic,jamison2006acyclic}.

As we saw at the beginning of this section, the bound in
Corollary~\ref{cor:grid} is sharp for $d=2$ and $d=3$. To prove sharpness in every dimension, we find an interior vertex of a sufficiently large grid around which the argument for tori applies.

\begin{theorem}\label{thm:gridexact}
For every $d\ge2$, there exists an integer $N_d$ such that $\chis(G_d)=d+3$ whenever $n_i\ge N_d$ for all $i$.
\end{theorem}

\begin{proof}
In view of Corollary~\ref{cor:grid}, it suffices to prove the lower bound for $G_d=G(n,\ldots,n)$ with $n$ sufficiently large, since every grid with $n_i\ge n$ for all $i$ contains $G_d$ as a subgraph.

Suppose that $G_d$ admits a star coloring with $d+2$ colors, and define $S(v)$ as in the proof of Theorem~\ref{thm:toruslower}. Let $A$ be the set of interior
vertices $v$ for which $|S(v)|<d$, and let $B$ be the set of edges $uv$ for which both $u\in S(v)$ and $v\in S(u)$ hold. Since every edge satisfies at least one of these conditions, we have
\[
 d(n-1)n^{d-1}+|B|=\sum_{v\in V(G_d)}|S(v)|
 \le dn^d-|A|+2dn^{d-1}.
\]
Here we used that $|S(v)|\le d$ at interior vertices, while $|S(v)|\le d+1$ at boundary vertices, of which there are at most $2dn^{d-1}$. Hence $|A|+|B|\le3dn^{d-1}$.

Let $X$ consist of the boundary vertices, the vertices in $A$ and the endpoints of the edges in $B$. Then $|X|\le 8dn^{d-1}$. A ball of radius three in $G_d$ contains at most
\[
 b_d=1+6d+12\binom{d}{2}+8\binom{d}{3}
\]
vertices, as we see by counting the vertices that differ from the center in zero, one, two or three coordinates. Thus, if $n>8db_d$, fewer than $n^d$ vertices lie within distance three of $X$.

Choose a vertex $v$ at distance greater than three from $X$. Every vertex $u$ within distance three of $v$ has degree $2d$ and satisfies $|S(u)|=d$, and every edge in this ball satisfies exactly one of the two conditions above. These are
precisely the properties used after the counting argument in the proof of Theorem~\ref{thm:toruslower}. Indeed, the argument for opposite neighbors and the proof of~\eqref{eq:opposite-torus} use these properties only within distance two of the vertex under consideration. Applying them at $v$ and at its neighbors therefore gives the same contradiction. We may thus take $N_d=8db_d+1$.
\end{proof}

We conclude with products of three cycles. Recall that Han et
al.~\cite{han2016star} conjectured that the star chromatic number of a product of three cycles is $6$ if all three lengths are even, and $7$ otherwise. They verified the first assertion when each cycle length is a multiple of $4$ or $6$~\cite{han2016star}. The following consequence of Theorem~\ref{thm:three} disproves the second assertion.

\begin{corollary}[Three cycles]\label{cor:threecycles}
Let $i,j\ge1$ and $n\ge3$ with $n\ne5$. Then $\chis(C_{6i}\bx C_{6j}\bx C_n)=6$.
\end{corollary}
\begin{proof}
A cycle whose length is divisible by $6$ is bipartite and admits a $2$-distance coloring with three colors by Lemma~\ref{lem:linear}(i), while $\chis(C_n)=3$
for $n\ne5$~\cite{fertin2004star}. Hence
Theorem~\ref{thm:three} gives $\chis(C_{6i}\bx C_{6j}\bx C_n)\le6$, and the reverse inequality follows from Theorem~\ref{thm:toruslower}.
\end{proof}

Corollary~\ref{cor:threecycles} confirms the first part of the conjecture for $C_{6i}\bx C_{6j}\bx C_n$ whenever $n$ is even, while providing infinitely many counterexamples to the second part when $n$ is odd and $n\ne5$. The smallest counterexample in this family is $C_6\bx C_6\bx C_3$. Writing its vertices as $(x,y,w)$ with $x,y\in\Z_6$ and $w\in\Z_3$, the coloring~\eqref{eq:three}
is
\[
 c(x,y,w)=
 \begin{cases}
 (0,\,x+w \bmod 3),& x+y\text{ even},\\
 (1,\,y+w \bmod 3),& x+y\text{ odd},
 \end{cases}
\]
which is a star coloring with six colors.

\section{Concluding remarks}\label{sec:open}

It is natural to ask why the exact values in Corollary~\ref{cor:starcube} are obtained for dimensions of the form $d=2^{r+1}-2$. When we write $Q_{2m}=Q_m\bx Q_m$, the upper bounds in Theorem~\ref{thm:product} meet the lower bounds~\eqref{eq:known} and~\eqref{eq:SA} only if $\chi_2(Q_m)=m+1$. Now, in a $2$-distance coloring of $Q_m$ with $m+1$ colors, each closed neighborhood $N(v)\cup\{v\}$ contains exactly one vertex of each color. Thus, if $A$ is any color class, counting the closed neighborhoods containing a vertex of $A$ gives
\[
 (m+1)|A|=2^m,
\]
which implies that $m+1$ is a power of two. Conversely, whenever $m+1$ is a power of two, Lemma~\ref{lem:syndrome} gives such a coloring.

We believe that these upper bounds extend to all dimensions in the following form.

\begin{conjecture}\label{conj:upper}
For every $d\ge3$,
\[
 \textrm{(i)}\quad \chia(Q_d)\le\lceil d/2\rceil+2,
 \qquad
 \textrm{(ii)}\quad \chis(Q_d)\le\lceil d/2\rceil+3.
\]
\end{conjecture}

It suffices to prove both assertions for even $d=2m$, since every coloring of $Q_{2m}$ restricts to $Q_{2m-1}$ and the conjectured upper bounds are the same in both dimensions. Together with the lower bounds~\eqref{eq:known} and~\eqref{eq:SA}, the conjecture would determine both chromatic numbers in every even dimension and leave at most two possible values for each in odd dimensions. By Corollary~\ref{cor:starcube}, the conjecture holds for $d\in\{2^{r+1}-3,2^{r+1}-2\}$, where $r\ge2$. A weaker question is whether there exists a constant $C$ such that $\chis(Q_d)\le\lceil d/2\rceil+C$ for every $d$.

By Theorem~\ref{thm:gridexact}, every sufficiently large $d$-dimensional grid has star chromatic number $d+3$. What is the least integer $N_d$ for which this holds whenever $n_i\ge N_d$ for all $i$?

It is natural to ask whether an analogous result holds for tori. For $d=2$, the result of Akbari et al.~\cite{akbari2019star} gives an affirmative answer. For every $d\ge3$, does there exist an integer $M_d$ such that
\[
 \chis(TG_d)=d+3
\]
whenever $n_i\ge M_d$ for all $i$?

Another direction is to consider proper colorings in which no
path on $k$ vertices is bichromatic, where $k\ge5$. For two-dimensional grids, K\i rt\i \c{s}o\u{g}lu and \"Ozkahya~\cite{kirtisoglu2024paths} settled the cases $k=5,6$. Confirming their conjecture, Keskink\i l\i\c{c} and \"Ozkahya~\cite{keskinkilic2026grids} showed that four colors
are necessary and sufficient whenever both paths have at least
$k-2$ vertices. Since every star coloring avoids bichromatic
paths on $k$ vertices for every $k\ge5$, it follows from
Corollary~\ref{cor:grid} that $d+3$ colors suffice for $d$-dimensional grids. Can this bound be improved for $d\ge3$?

\section*{Declaration of generative AI use}

During the preparation of this work the author used Anthropic's Claude to explore coloring constructions, and develop proofs. In particular, these tools helped derive the local argument in Theorem~\ref{thm:toruslower} and its extension to grids in Theorem~\ref{thm:gridexact}. After using this tool, the author reviewed and edited the content substantially and takes full responsibility for the content of the paper.

\bibliographystyle{unsrtnat}
\bibliography{ref}

\end{document}